\documentclass{article}
\usepackage{amsfonts}
\usepackage{amsmath,amssymb}

\newtheorem{theorem}{Theorem}

\newtheorem{corollary}[theorem]{Corollary}

\newtheorem{proposition}[theorem]{Proposition}

\newenvironment{proof}[1][Proof]{\noindent\textbf{#1.} }{\ \rule{0.5em}{0.5em}}
\begin{document}

\title{On the location of the minimal sample spacing:\\
exact distributions and asymptotic properties}
\author{Ismihan Bayramoglu (Bairamov)\\
{\small Department of Mathematics, Izmir University of Economics}}
\date{December 2026}
\maketitle

\begin{abstract}
We study the midpoint of the shortest interior spacing between consecutive
order statistics in an independent sample from an absolutely continuous
distribution. An exact joint density of the midpoint, the minimum spacing
and its rank is obtained in terms of restricted ordered integrals, which
admit a recursive evaluation. For uniform and exponential populations,
conditional beta and exponential-spacing representations yield explicit
finite-sample distribution functions and densities. In the exponential case,
the midpoint is stochastically larger than an exponential random variable
with twice the parent rate, and its exact Wasserstein distance from this
limiting distribution is obtained. Under square integrability of the parent
density, the midpoint converges to the normalized squared density,
independently of the suitably normalized minimum spacing, as a consequence
of the classical minimum-interpoint-distance theorem. A Monte Carlo study
illustrates the finite-sample formulas and convergence for uniform and
exponential samples.

\end{abstract}

\section{Introduction}

The distributional theory of sample spacings is a classical topic in
mathematical statistics; see Pyke (1965). Poisson limit methods for short
interpoint distances were developed by Silverman and Brown (1978). The
process-level results of Kanagawa et al. (1992) characterize both the size
and the location of the minimum interpoint distance for square-integrable
densities. Related work on statistics associated with minimal spacings and
record exceedances includes Bairamov and Eryilmaz (2000), while ordered
uniform spacings were studied by Bairamov et al. (2010). The asymptotic
theory of higher-order record spacings is considered in Bayramoglu and
Stepanov (2024).

Here the object of interest is the midpoint of the shortest interval between
two consecutive observations. In contrast to the convention used in Section
2 of Bairamov and Eryilmaz (2000), we exclude the spacing between zero and
the first order statistic, and, for bounded support, exclude both boundary
spacings. Our focus is exact finite-sample distribution theory, tractable
special cases, and quantitative comparison with the known first-order limit.
The general asymptotic law is explicitly attributed to Kanagawa et al
(1992), rather than claimed as a new limit theorem.

Let $X_1,\ldots,X_n$, $n\ge2$, be i.i.d. with absolutely continuous
distribution function $F$ and density $f$. Write $X_{(1)}<\cdots<X_{(n)}$
for their order statistics and define 
\begin{equation}  \label{def}
\begin{aligned}
M_n&=\min_{2\le i\le n}\bigl(X_{(i)}-X_{(i-1)}\bigr),\\
\nu&=\operatorname*{arg\,min}_{2\le i\le n}
       \bigl(X_{(i)}-X_{(i-1)}\bigr),\\
\zeta_n&=\tfrac12\bigl(X_{(\nu-1)}+X_{(\nu)}\bigr).
\end{aligned}
\end{equation}
The minimizer is unique almost surely, since ties in gaps lie in a finite
union of hyperplanes of Lebesgue measure zero. Section 2 develops the
general finite-sample law; Section 3 presents the limiting law; Sections 4
and 5 give explicit examples and Section 6 reports simulations.

\section{General finite-sample distribution}

For $m\geq 1$, $a<b$ and $t\geq 0$, define 
\begin{equation}
H_{m}(a,b;t)=\int_{\substack{ a<x_{1}<\cdots <x_{m}<b  \\ x_{i+1}-x_{i}>t,\
1\leq i<m}}\prod_{i=1}^{m}f(x_{i})\,d\mathbf{x}.
\end{equation}%
Set $H_{0}=1$ (also for empty intervals), and $H_{m}=0$ if $m\geq 1$ and $%
a\geq b$. Infinite endpoints are allowed. Thus $m!H_{m}$ is the probability
that $m$ independent observations lie in $(a,b)$ with all interior spacings
exceeding $t$. Integrating over the smallest observation gives 
\begin{equation}
H_{m}(a,b;t)=\int_{a}^{b}f(x)H_{m-1}(x+t,b;t)\,dx.  \label{rec}
\end{equation}%
In particular, $H_{1}(a,b;t)=F(b)-F(a)$ and $H_{m}(a,b;0)=[F(b)-F(a)]^{m}/m!$
for $a<b$.

\begin{theorem}
\label{joint}
The joint subdensity of $(\zeta _{n},M_{n},\nu )$ with respect
to Lebesgue measure in $(z,t)$ and counting measure in $k$ is, for $t>0$ and 
$2\leq k\leq n$, 
\begin{align}
p_{n,k}(z,t)={}& n!f(z-t/2)f(z+t/2)  \notag \\
& \times H_{k-2}(-\infty ,z-3t/2;t)H_{n-k}(z+3t/2,\infty ;t).  \label{p}
\end{align}%
The joint density of $(\zeta _{n},M_{n})$ is $p_{n}(z,t)=%
\sum_{k=2}^{n}p_{n,k}(z,t)$.
\end{theorem}

\begin{proof}
Fix the adjacent endpoints $u=X_{(k-1)}$ and $v=X_{(k)}$ with $v-u=t$. Every observation to their left must be below $u-t$; every observation to their right must exceed $v+t$. Within either remaining group all consecutive gaps must exceed $t$. Conversely these conditions ensure that $(u,v)$ is the unique minimum gap. Integrating the ordered sample density $n!\prod_i f(x_i)$ over the two groups gives the product of the two restricted ordered integrals. The change of variables $u=z-t/2$, $v=z+t/2$ has absolute Jacobian one, yielding \eqref{p}.
\end{proof}%

\begin{corollary}
The midpoint density and distribution function are 
\begin{equation}  \label{marginal}
f_{\zeta_n}(z)=\sum_{k=2}^n\int_0^\infty p_{n,k}(z,t)\,dt,\qquad
F_{\zeta_n}(z)=\int_{-\infty}^z f_{\zeta_n}(y)\,dy.
\end{equation}
Also $\mathbb{P}(\nu=k)=\int_{\mathbb{R}}\int_0^\infty p_{n,k}(z,t)\,dt\,dz$.
\end{corollary}

For $n=2$, the density reduces to $2\int_{\mathbb{R}}f(x)f(2z-x)\,dx$. For $%
n=3$ it becomes 
\begin{align}
f_{\zeta_3}(z)=6\int_0^\infty & f(z-t/2)f(z+t/2)  \notag \\
&\times [F(z-3t/2)+1-F(z+3t/2)]\,dt.
\end{align}
For symmetric $f$ about $\mu$, reflection of the sample proves $(\zeta_n,M_n)%
\overset{d}{=}(2\mu-\zeta_n,M_n)$. Hence $\mathbb{E}\zeta_n=\mu$ whenever
the mean exists, and $\operatorname{Cov}(\zeta_n,M_n)=0$ whenever the relevant
moments exist. This does not imply independence.

\section{Asymptotic distribution}

Let $C_{f}=\int_{\mathbb{R}}f^{2}(x)\,dx$. Assume $f\in L^{2}(\mathbb{R})$,
so $0<C_{f}<\infty $.

\begin{theorem}[Consequence of Kanagawa et al. (1992)]
\label{limit}
As $n\rightarrow \infty $, 
\begin{equation}
(\zeta _{n},n^{2}M_{n})\overset{d}{\rightarrow }(Z,T),\qquad f_{Z}(z)=\frac{f^{2}(z)}{C_{f}},\quad T\sim \operatorname{Exp}(C_{f}),\quad Z\perp T.  \label{lim}
\end{equation}%
In particular, the limiting joint density is $f^{2}(z)e^{-C_{f}t}$ for $z\in 
\mathbb{R}$, $t>0$.
\end{theorem}

\begin{proof}
The minimum interpoint distance equals $M_n$. Let $L_n$ be the observation
from the closest pair having the larger original sample index. Theorem 2.1,
equation (2.1), of Kanagawa et al. (1992), specialized to dimension one and
sample-time parameter one, gives 
\begin{equation*}
\lim_{n\to\infty}\mathbb{P}(n^2M_n>t,L_n\in A) =e^{-C_ft}\frac{\int_A
f^2(x)\,dx}{C_f}
\end{equation*}
for intervals $A$ and $t>0$; the unit ball in dimension one has length two.
This establishes the joint convergence of $(L_n,n^2M_n)$. Since $%
|L_n-\zeta_n|=M_n/2=o_P(1)$, Slutsky's theorem gives \eqref{lim}.
\end{proof}

For intuition, a fixed pair has probability asymptotic to $%
2tn^{-2}\int_{A}f^{2}(z)\,dz$ of having midpoint in $A$ and distance at most 
$t/n^{2}$. This follows from continuity of translations in $L^{2}$ and
Cauchy--Schwarz. Multiplication by $\binom{n}{2}$ gives limiting mean $%
t\int_{A}f^{2}$, explaining the Poisson intensity and squared-density
weighting.

\begin{corollary}
With $F^{-1}$ the generalized quantile function, 
\begin{equation*}
(\nu/n,\zeta_n,n^2M_n)\xrightarrow{d}(F(Z),Z,T), \qquad f_{F(Z)}(u)=\frac{%
f(F^{-1}(u))}{C_f}\quad\text{a.e. on }(0,1).
\end{equation*}
\end{corollary}

\begin{proof}
The empirical cdf satisfies $F_n(\zeta_n)=(\nu-1)/n$ almost surely.
Glivenko--Cantelli implies $|\nu/n-F(\zeta_n)|\le\|F_n-F\|_\infty+1/n\to0$
almost surely. Apply the continuous mapping and Slutsky theorems. The
density follows by the probability integral transform and change of measure
from $f$ to $f^2/C_f$.
\end{proof}

Absolute continuity alone does not ensure this limit: for example $%
f(x)=\alpha x^{\alpha -1}\mathbf{1}_{(0,1)}(x)$ is not square-integrable
when $0<\alpha \leq 1/2$. Such singular cases require separate scaling and
localization analysis. The limiting density is the order-two escort density;
its normalizing constant is $C_{f}=e^{-H_{2}(f)}$ for differential R\'{e}nyi
entropy $H_{2}(f)=-\log C_{f}$.

\section{Uniform samples}

Suppose $X_i\sim U(0,1)$. Define $D_1=X_{(1)}$, $D_i=X_{(i)}-X_{(i-1)}$ for $%
2\le i\le n$, and $D_{n+1}=1-X_{(n)}$. The vector has Dirichlet$(1,\ldots,1)$
distribution. By exchangeability, $\nu$ is uniform on $\{2,\ldots,n\}$ and
independent of $M_n$. Translating the $n-1$ interior spacings by $t$ gives 
\begin{equation}  \label{uniformgap}
\mathbb{P}(M_n>t)=[1-(n-1)t]^n,\quad 0\le t\le1/(n-1).
\end{equation}
In particular, $(n-1)M_n\sim\operatorname{Beta}(1,n)$ and $\mathbb{E }M_n=1/(n^2-1)$.

\begin{proposition}
\label{unif}
Conditionally on $\nu=k$, the midpoint has representation 
\begin{equation}  \label{urep}
\zeta_n\overset{d}{=}a_k M_n+[1-(n-1)M_n]B_k,
\end{equation}
where $a_k=k-3/2$, $B_k\sim\operatorname{Beta}(k-1,n-k+1)$ and $B_k$ and $M_n$ are
independent.
\end{proposition}

\begin{proof}
Condition on $M_n=t,\nu=k$. Subtract $t$ from all interior spacings,
including the minimal one. The latter becomes zero and the remaining $n$
residual spacings, divided by $1-(n-1)t$, are uniform on the unit simplex.
The sum of the first $k-1$ residual coordinates has beta distribution with
parameters $k-1,n-k+1$. Adding back the $k-2$ full gaps and half the minimal
gap proves \eqref{urep}. The conditional normalized residual law does not
depend on $t$.
\end{proof}

Writing $I_x(a,b)$ for the regularized incomplete beta function, extended by
zero for $x\le0$ and one for $x\ge1$, gives for $0\le z\le1$ 
\begin{align}  \label{ucdf}
F_{\zeta_n}(z)=n\sum_{k=2}^n\int_0^{1/(n-1)} &[1-(n-1)t]^{n-1}  \notag \\
&\times I_{(z-a_kt)/(1-(n-1)t)}(k-1,n-k+1)\,dt.
\end{align}
Put $b_k=n-k+1/2$ and $h_k(z)=\min(z/a_k,(1-z)/b_k)$. The density on $(0,1)$
is 
\begin{equation}  \label{updf}
f_{\zeta_n}(z)=n!\sum_{k=2}^n\frac{%
\int_0^{h_k(z)}(z-a_kt)^{k-2}(1-z-b_kt)^{n-k}\,dt}{(k-2)!(n-k)!}.
\end{equation}
Indeed, the beta density under the affine transformation in \eqref{urep} has
denominator $[1-(n-1)t]^{n-1}$, canceled by the density in \eqref{uniformgap}%
. The integrals in \eqref{updf} are polynomials in $t$ and can be evaluated
by binomial expansion; hence the density is piecewise polynomial. For $n=2$
it is $4\min(z,1-z)$ on $(0,1)$.

Let $V_n$ have conditional law $B_k$ given $\nu=k$. The uniform mixture of
the beta order-statistic densities is exactly $U(0,1)$. Taking $M_n$
independent of $(V_n,\nu)$ in \eqref{urep} gives a coupling satisfying 
\begin{equation*}
|\zeta_n-V_n|\le(n-3/2)M_n.
\end{equation*}
Therefore $W_1(\mathcal{L}(\zeta_n),U(0,1))\le(n-3/2)/(n^2-1)$. Reflection
yields $\mathbb{E}\zeta_n=1/2$ and zero covariance with $M_n$. Theorem \ref%
{limit} gives $\zeta_n\Rightarrow U(0,1)$ and $n^2M_n\Rightarrow\operatorname{Exp}%
(1) $ independently; bounded support ensures convergence of all positive
integer moments.

\section{Exponential samples and other examples}

\subsection{Exponential distribution}

Suppose $X_i\sim\operatorname{Exp}(\lambda)$ in the rate parameterization. The
spacings $D_i$ are independent with rates $(n-i+1)\lambda$. The exponential
race over the interior spacings gives 
\begin{equation}  \label{race}
M_n\sim\operatorname{Exp}(\Lambda_n),\quad \Lambda_n=\lambda n(n-1)/2,\qquad \mathbb{%
P}(\nu=k)=\frac{2(n-k+1)}{n(n-1)},
\end{equation}
and $M_n\perp\nu$; this follows by integrating the joint subdensity $%
\lambda(n-k+1)e^{-\Lambda_nt}$.

\begin{proposition}
\label{exprep}
Conditionally on $\nu=k$, $\zeta_n\overset{d}{=}Y_k+W_k$,
where $Y_k$ has the law of the $(k-1)$th order statistic of an independent
exponential sample of size $n$, $W_k\sim\operatorname{Exp}(\beta_k)$, and $Y_k\perp
W_k$, with $\beta_k=\lambda n(n-1)/(2k-3)$.
\end{proposition}

\begin{proof}
Given the minimal gap $M_n=t$ and its index $k$, the remaining interior
spacings have independent residual exponential distributions after
subtracting $t$, by memorylessness. The first spacing is unaffected. In the
midpoint, $k-2$ full interior spacings preceding the minimum and one half of
the minimal spacing contribute $(k-3/2)t$; the remaining sum has the stated
order-statistic law. The residual distribution is independent of $t$, which
proves the claim using \eqref{race}.
\end{proof}

The density of $Y_k$ is 
\begin{equation*}
g_k(y)=\frac{\lambda n!}{(k-2)!(n-k+1)!}(1-e^{-\lambda
y})^{k-2}e^{-\lambda(n-k+2)y}.
\end{equation*}
Thus for $z\ge0$ the cdf is 
\begin{align}  \label{ecdf}
F_{\zeta_n}(z)={}&\frac{2\lambda}{n(n-1)}\sum_{k=2}^n\frac{n!}{(k-2)!(n-k)!}
\notag \\
&\times\int_0^z(1-e^{-\beta_k(z-y)})(1-e^{-\lambda
y})^{k-2}e^{-\lambda(n-k+2)y}\,dy.
\end{align}
Let $a_{kj}=\lambda(n-k+2+j)$ and 
\begin{equation*}
Q(a,b;z)=%
\begin{cases}
(e^{-az}-e^{-bz})/(b-a), & a\ne b, \\ 
ze^{-az}, & a=b.%
\end{cases}%
\end{equation*}
Expansion of the binomial factor in \eqref{ecdf} yields 
\begin{align}
F_{\zeta_n}(z)
&=\frac{2\lambda}{n(n-1)}
  \sum_{k=2}^n\frac{n!}{(k-2)!(n-k)!}
  \sum_{j=0}^{k-2}(-1)^j\binom{k-2}{j}
  \notag\\
&\quad\times
  \left[\frac{1-e^{-a_{kj}z}}{a_{kj}}
        -Q(a_{kj},\beta_k;z)\right], \\
f_{\zeta_n}(z)
&=\frac{2\lambda}{n(n-1)}
  \sum_{k=2}^n\frac{n!\beta_k}{(k-2)!(n-k)!}
  \sum_{j=0}^{k-2}(-1)^j\binom{k-2}{j}
  Q(a_{kj},\beta_k;z).
\end{align}
The Laplace transform for $s\ge0$ is 
\begin{equation}
\mathbb{E }e^{-s\zeta_n}=\sum_{k=2}^n\frac{2\lambda(n-k+1)}{\lambda
n(n-1)+(2k-3)s} \prod_{j=n-k+2}^n\frac{\lambda j}{\lambda j+s}.
\end{equation}
When $n=2$, the distribution is Gamma$(2,2\lambda)$, with cdf $1-(1+2\lambda
z)e^{-2\lambda z}$.

\begin{proposition}
\label{wasser}
For all $n\ge2$, $\zeta_n\ge_{\mathrm{st}}Z$ where $Z\sim%
\operatorname{Exp}(2\lambda)$, and 
\begin{align}
\mathbb{E}\zeta_n&=\frac1{2\lambda}+\frac{2n-1}{3\lambda n(n-1)}, \\
W_1(\mathcal{L}(\zeta_n),\mathcal{L}(Z))&=\frac{2n-1}{3\lambda n(n-1)},
\label{w1} \\
\operatorname{Cov}(\zeta_n,n^2M_n)&=\frac{2(2n-1)}{3\lambda^2(n-1)^2}.
\end{align}
\end{proposition}

\begin{proof}
Let $V_n$ have conditional law $Y_k$ given $\nu=k$. By summing $g_k$ with
the weights in \eqref{race} and applying the binomial theorem, $%
f_{V_n}(v)=2\lambda e^{-2\lambda v}$. Equivalently, $V_n$ is distributed as
the smaller of two uniformly selected sample observations, since its rank $%
k-1$ has weight $2(n-k+1)/(n(n-1))$. The joint residual representation is $%
\zeta_n\overset{d}{=}V_n+(\nu-3/2)M_n$ with $M_n$ independent of $(V_n,\nu)$%
. This is a monotone coupling, giving stochastic dominance. Since $\mathbb{E}%
\nu=(n+4)/3$ and $\mathbb{E }M_n=1/\Lambda_n$, the mean formula follows. For
stochastically ordered integrable laws on the line, the Wasserstein distance
equals the difference of means (the coupling attains the lower bound given
by Jensen's inequality). Finally the covariance equals $n^2\mathbb{E}%
(\nu-3/2)\operatorname{Var}(M_n)$, giving the stated result.
\end{proof}

Equation \eqref{w1} gives an exact $O(n^{-1})$ convergence rate in $W_1$.
Theorem \ref{limit} yields $\zeta_n\Rightarrow\operatorname{Exp}(2\lambda)$, $%
n^2M_n\Rightarrow\operatorname{Exp}(\lambda/2)$ independently, and $\nu/n\Rightarrow%
\operatorname{Beta}(1,2)$.

\subsection{Other parent distributions}

Table \ref{limits} follows directly by normalizing $f^2$. Gamma parameters
are shape and rate; normal parameters are mean and variance; Laplace
parameters are location and scale. 
\begin{table}[htbp]
\caption{Limiting distributions of the midpoint.}
\label{limits}\centering%
\begin{tabular}{lll}
\hline
Parent & $C_f$ & Limit of $\zeta_n$ \\ \hline
$U(a,b)$ & $1/(b-a)$ & $U(a,b)$ \\ 
$\operatorname{Exp}(\lambda)$ & $\lambda/2$ & $\operatorname{Exp}(2\lambda)$ \\ 
$N(\mu,\sigma^2)$ & $1/(2\sigma\sqrt\pi)$ & $N(\mu,\sigma^2/2)$ \\ 
Gamma$(\alpha,\lambda)$ & $\lambda\Gamma(2\alpha-1)/(2^{2\alpha-1}\Gamma(%
\alpha)^2)$ & Gamma$(2\alpha-1,2\lambda)$ \\ 
Beta$(\alpha,\beta)$ & $B(2\alpha-1,2\beta-1)/B(\alpha,\beta)^2$ & Beta$%
(2\alpha-1,2\beta-1)$ \\ 
Laplace$(\mu,b)$ & $1/(4b)$ & Laplace$(\mu,b/2)$ \\ \hline
\end{tabular}%
\\[3pt]
{\small Gamma: $\alpha>1/2$; beta: $\alpha,\beta>1/2$. }
\end{table}

\section{Monte Carlo study}

We used NumPy's default random generator with seed 20261207 to generate $%
B=100{,}000$ independent samples for each of $n=2,5,10,20,50,100,500$, for
both $U(0,1)$ and $\operatorname{Exp}(1)$, totaling 1.4 million replications. Each
sample was sorted, its interior spacings computed, and the midpoint and
scaled minimum retained. The empirical cdf $\widehat{F}_{n,B}$ was compared
with the limiting cdf $G$ using $D_{n,B}=\sup_{z}|\widehat{F}_{n,B}(z)-G(z)|$%
. Exact finite-sample cdfs were also evaluated for $n\leq 20$ using 96-point
Gauss--Legendre quadrature and a grid of 1001 points (uniform $[0,1]$,
exponential $[0,5]$). The code and numerical output accompany this
manuscript. 
\begin{table}[tbph]
\caption{Simulation results for Uniform(0,1). $D$ is the empirical distance
from the limiting midpoint cdf; $\protect\rho $ is the empirical correlation
with $n^{2}M_{n}$.}
\label{tab:uniform}\centering%
\begin{tabular}{rrrrrrr}
\hline
$n$ & Mean & Exact mean & Variance & $D$ & Mean $n^2M_n$ & $\rho$ \\ \hline
2 & 0.49908 & 0.50000 & 0.04154 & 0.12672 & 1.33453 & 0.00399 \\ 
5 & 0.49926 & 0.50000 & 0.07827 & 0.01800 & 1.04838 & -0.00173 \\ 
10 & 0.50138 & 0.50000 & 0.08186 & 0.00511 & 1.00550 & 0.00241 \\ 
20 & 0.50147 & 0.50000 & 0.08340 & 0.00345 & 0.99892 & 0.00219 \\ 
50 & 0.50023 & 0.50000 & 0.08323 & 0.00186 & 1.00109 & 0.00119 \\ 
100 & 0.49973 & 0.50000 & 0.08331 & 0.00192 & 1.00004 & -0.00305 \\ 
500 & 0.50035 & 0.50000 & 0.08335 & 0.00161 & 1.00308 & -0.00560 \\ \hline
\end{tabular}%
\end{table}
\begin{table}[tbph]
\caption{Simulation results for Exponential(1). $D$ is the empirical
distance from the limiting midpoint cdf; $\protect\rho $ is the empirical
correlation with $n^{2}M_{n}$.}
\label{tab:exponential}\centering%
\begin{tabular}{rrrrrrr}
\hline
$n$ & Mean & Exact mean & Variance & $D$ & Mean $n^2M_n$ & $\rho$ \\ \hline
2 & 1.00078 & 1.00000 & 0.49922 & 0.36880 & 4.00797 & 0.70537 \\ 
5 & 0.65172 & 0.65000 & 0.35822 & 0.11116 & 2.50987 & 0.25113 \\ 
10 & 0.56982 & 0.57037 & 0.29795 & 0.05686 & 2.22804 & 0.12663 \\ 
20 & 0.53243 & 0.53421 & 0.26920 & 0.02883 & 2.10666 & 0.06585 \\ 
50 & 0.51573 & 0.51347 & 0.26173 & 0.01558 & 2.04764 & 0.02858 \\ 
100 & 0.50369 & 0.50670 & 0.25205 & 0.00395 & 2.01628 & 0.00996 \\ 
500 & 0.50299 & 0.50133 & 0.25287 & 0.00351 & 2.00764 & 0.00445 \\ \hline
\end{tabular}%
\end{table}
\begin{table}[tbph]
\caption{Maximum grid-based discrepancies between empirical and exact
finite-sample cdfs.}
\label{checks}\centering%
\begin{tabular}{rrr}
\hline
$n$ & Uniform & Exponential \\ \hline
2 & 0.002832 & 0.001699 \\ 
5 & 0.002161 & 0.003158 \\ 
10 & 0.003773 & 0.002713 \\ 
20 & 0.003727 & 0.001549 \\ \hline
\end{tabular}%
\end{table}
Tables \ref{tab:uniform} and \ref{tab:exponential} show close agreement with
the exact means and convergence of the variances toward $1/12$ and $1/4$,
respectively. The uniform midpoint cdf appears to approach its limit faster
than the exponential midpoint cdf in these experiments. For large $n$, Monte
Carlo error is comparable to the observed discrepancies; these simulations
do not determine the true asymptotic rate. Table \ref{checks} shows that all
grid-based deviations from the finite-sample formulas are below 0.004. This
is comparable to the usual 95\% empirical-cdf fluctuation scale $1.36/\sqrt{B%
}\approx 0.00430$. The uniform covariance is zero by reflection symmetry at every sample size. Exponential correlations decline toward zero, in agreement with Proposition \ref{wasser}. These correlations are only a diagnostic, not a
proof of asymptotic independence, which follows from Theorem \ref{limit}.

\section{Concluding remarks}

The restricted-integral representation gives a general method to obtain the
exact joint law of the location, length and rank of the shortest interior
spacing. The uniform and exponential cases simplify through beta and
exponential residual distributions, respectively. The exact exponential
stochastic ordering and Wasserstein error quantify the finite-sample
correction to the classical limit. Future work may consider weighted
locations of the shortest gap, joint distributions of locations of the first
several ordered gaps, higher-order asymptotic expansions, and exchangeable
samples.

\bigskip 

\section{Statement on use of AI: }

During the preparation of this work the author used ChatGPT (GPT-6) for some technical calculations, language and for preparing the manuscript in LaTeX.  After using this tool/service, the author reviewed and edited the
content as needed and takes full responsibility for the content of the
published article.

\section{Declaration of Competing interests }

Regarding this manuscript there are no competing interests including,
employment, consultancies, stock ownership, honoraria, paid expert testimony,
patent applications or registrations, grants or other funding, or
affiliation with the journal as an editor or advisory board member.

\section{Funding Sources}

This research did not receive any specific grant from funding agencies in
the public, commercial, or not-for-profit sectors.

\section{Data availability}
No data was used for the research described in the article. 

\bigskip 

\bigskip 

\end{document}